\documentclass[amstex,12pt, amssymb]{article}

\usepackage{mathtext}
\usepackage[cp1251]{inputenc}
\usepackage[T2A]{fontenc}
\usepackage[dvips]{graphicx}
\usepackage{amsmath}
\usepackage{amssymb}
\usepackage{amsxtra}
\usepackage{latexsym}
\usepackage{ifthen}

\newcounter{lemma}[section]

\newcounter{corollary}[section]

\newcounter{remark}[section]

\newcounter{theorem}[section]

\newcounter{proposition}[section]

\newcounter{example}

\numberwithin{equation}{section}

\begin{document}

\markboth{V.~DESYATKA, Z.~KOVBA, E.~SEVOST'YANOV}{\centerline{ON
EXTENSION OF UNCLOSED MAPPINGS }}

\def\cc{\setcounter{equation}{0}
\setcounter{figure}{0}\setcounter{table}{0}}

\overfullrule=0pt


\author{VICTORIA DESYATKA, ZARINA KOVBA, EVGENY SEVOST'YANOV}

\title{
{\bf ON EXTENSION OF UNCLOSED MAPPINGS IN METRIC SPACES}}

\date{\today}
\maketitle

\begin{abstract} We study the boundary behavior of open discrete
mappings between domains with possibly non-regular boundaries in
metric spaces, focusing on non-closed mappings that need not
preserve the boundary of the domain. Using the prime end approach,
we establish results on continuous boundary extension.
\end{abstract}


\section{Introduction}

This note addresses continuous boundary extension via prime ends for
mappings in metric spaces. Prime-end extension problems have been
studied by many authors; see, e.g., \cite{A}, \cite{ABBS},
\cite{Na$_1$}, \cite{KR}, and \cite{RV}. Earlier, in \cite{Sev$_1$}
and \cite{KS$_1$}, we considered related questions, with
\cite{Sev$_1$} devoted to open, discrete, and closed mappings in
metric spaces, relying on the prime end framework of \cite{A} and
\cite{ABBS}.

\medskip
Here we extend \cite{Sev$_1$} to mappings that are not necessarily
closed (so they may fail to map boundaries into boundaries). In
Euclidean spaces, analogous results were obtained in \cite{KS$_1$},
\cite{KS$_2$}, and \cite{KS$_3$}, while standard boundary extension
for non-closed mappings was examined in \cite{DS} and later extended
to metric spaces in \cite{Cr}.

\medskip
Following \cite{A} and \cite{ABBS} (cf.\ \cite{Sev$_1$}), let $(X,
d, \mu)$ be a metric space with measure $\mu$, and call an open
path-connected subset of $X$ a domain. A space $X$ is locally (path)
connected if each $x\in X$ admits a (path) connected neighborhood.
The Mazurkiewicz distance $d_{M}$ on $X$ is given by $d_{M}(x,
y)=\inf d(E)$ over connected sets $E\subset X$ with $x, y\in E$.
Clearly, $d_{M}$ is a metric on $X$. For a path $\gamma$ in $X$, set
$d(\gamma):=\sup d(x,y)$ over $x,y\in\gamma$; for $x,y\in X$ we have
$d_{M}(x,y) \geqslant d(x,y)$. Write
$$B(x_0, r):= \{x\in X : d(x, x_0)< r\},
\qquad S(x_0, r):= \{x\in X : d(x, x_0) = r\}.$$
Throughout, $X$ is assumed complete and supporting a $p$-Poincar\'e
inequality, with a doubling measure $\mu$ (see \cite{ABBS}). Then
$X$ is locally connected (\cite[Section 2]{ABBS}) and proper
(\cite[Proposition 3.1]{BB}). If $X$ is connected as well, then for
some $C > 0$ and $q > 0$, all $x\in X$, $0 < r \leqslant R$, and
$y\in B(x,R)$,
\begin{equation*}
\frac{\mu(B(y,r))}{\mu(B(x,R))} \leqslant
C\left(\frac{r}{R}\right)^{q}\,,
\end{equation*}
see \cite[(2.2)]{ABBS}. For a bounded domain $\Omega \subsetneq X$
(nonempty, connected, open, distinct from $X$), denote by
$\overline{\Omega}^{M}$ the completion of $(\Omega, d_{M})$. For
$d_{M}$-Cauchy sequences $\{x_{n}\}_{n=1}^{\infty}$ and
$\{y_{n}\}_{n=1}^{\infty}$ in $\Omega$, write
$\{x_{n}\}_{n=1}^{\infty} \sim \{y_{n}\}_{n=1}^{\infty}$ when
$\lim_{n\rightarrow\infty} d_{M}(x_{n},y_{n}) = 0$.

\medskip
Any Cauchy sequence is equivalent to any subsequence. Identifying
equivalence classes with limits in $\Omega$ when they exist, we
define the $d_{M}$-boundary $\partial_{M}\Omega :=
\overline{\Omega}^{M}\setminus\Omega$. Since $X$ is proper, $\Omega$
is locally compact with respect to $d_{M}$ and thus open in
$\overline{\Omega}^{M}$. Moreover,
$$d_{M}(x^{*},y^{*}) = \lim_{n\rightarrow\infty} d_{M}(x_{n},y_{n})$$
for $x^{*} = \{x_{n}\}_{n=1}^{\infty}\in\overline{\Omega}^{M}$ and
$y^{*} = \{y_{n}\}_{n=1}^{\infty}\in\overline{\Omega}^{M}$ extends
$d_{M}$ consistently to $\overline{\Omega}^{M}$.

\medskip
A bounded connected set $E\subsetneq\Omega$ is called acceptable if
$\overline{E}\cap\partial\Omega \neq \emptyset$. As in \cite{ABBS},
$\overline{E}$ is compact and connected; since $E$ is infinite
(otherwise $\overline{E} = E\subset\Omega$), $\overline{E}$ is a
continuum (a connected compact set with at least two points).

\medskip
A sequence $\{E_{k}\}_{k=1}^{\infty}$ of acceptable sets forms a
chain if:
\begin{enumerate}
\item $E_{k+1}\subset E_{k}$ for all $k=1,2,\dots$,
\item $\operatorname{dist}(\Omega\cap\partial E_{k+1},
\Omega\cap\partial E_{k}) > 0$ for all $k=1,2,\dots$,
\item $\bigcap_{k=1}^{\infty}\overline{E_{k}} \subset \partial\Omega$,
\end{enumerate}
where $\operatorname{dist}(A,B) := \inf_{x\in A,\, y\in B} d(x,y)$;
cf.\ \cite{ABBS} and \cite{A}.

\medskip
A chain $\{E_{k}\}_{k=1}^{\infty}$ divides
$\{F_{k}\}_{k=1}^{\infty}$ if for each $k$ there exists $l_{k}$ with
$E_{l_{k}}\subset F_{k}$; chains dividing each other are equivalent.
An equivalence class of chains is an end $[E_{k}]$, with impression
$I[E_{k}]$ given by the impression of any representative chain. The
end boundary is denoted $E_{\Omega}$. An indivisible end is a prime
end, and the prime end boundary is denoted $E_{\Omega}$ (or
$\widetilde{E}_{\Omega}$).

\medskip A sequence $\{x_{n}\}_{n=1}^{\infty}$ in $\Omega$
converges to $[E_{k}]$ ($x_{n}\rightarrow [E_{k}]$,
$n\rightarrow\infty$) if for every $k$ there exists $n_{k}$ such
that $x_{n}\in E_{k}$ for all $n\geqslant n_{k}$. If
$x_{n}\rightarrow [E_{k}]$ and $[E_{k}]$ divides $[F_{k}]$, then
$x_{n}\rightarrow [F_{k}]$. This convergence induces a topology on
$\Omega\cup E_{\Omega}$ (\cite[Proposition 8.4]{ABBS}) in which a
set $C\subset \Omega\cup E_{\Omega}$ is closed whenever every
sequential limit $y\in\Omega\cup E_{\Omega}$ of elements of $C$ lies
in $C$.

\medskip
Put $\overline{\Omega}_{P} := \Omega\cup E_{\Omega}$. Call $\Omega$
finitely connected at $x_0\in\partial\Omega$ if for every $r>0$
there is an open set $G\subset X$ with $x_0\in G\subset B(x_0,r)$
such that $G\cap\Omega$ has finitely many components; if this holds
at every boundary point, $\Omega$ is finitely connected at the
boundary. From \cite{ABBS} we recall two facts.

\medskip
\begin{proposition}\label{pr3}
If $\Omega$ is finitely connected at the boundary, then every prime
end has a singleton impression, and every $x\in\partial\Omega$ is
the impression of an accessible prime end
(\cite[Theorem~10.8]{ABBS}).
\end{proposition}

\medskip
\begin{proposition}\label{pr2}
If $\Omega$ is finitely connected at the boundary, then there is a
homeomorphism $\Phi : \overline{\Omega}_{P} \rightarrow
\overline{\Omega}^{M}$ with
$\Phi|_{\Omega}=\operatorname{id}_{\Omega}$, and
$\overline{\Omega}_{P}$ is metrizable by $m_{P}(x,y) :=
d_{M}(\Phi(x),\Phi(y))$, inducing the same topology as sequential
convergence above (\cite[Corollary 10.9]{ABBS}).
\end{proposition}

\medskip
For a continuous path $\gamma:[a,b] \rightarrow X$ in $(X, d),$ its
length is $\sup\sum\limits_{i=1}^{k} d(\gamma(t_{i}),
\gamma(t_{i-1}))$ over all partitions $a=t_0 \leqslant t_1 \leqslant
\ldots \leqslant t_k = b$, and $\gamma$ is rectifiable if its length
is finite.

\medskip
For a path family $\Gamma$ in $X$, a Borel function $\rho : X
\rightarrow [0,\infty]$ is admissible ($\rho \in
\operatorname{adm}\Gamma$) if $\int_{\gamma} \rho\,ds \geqslant 1$
for every locally rectifiable $\gamma\in\Gamma$. For sets $E, F, G
\subset X$, $\Gamma(E,F,G)$ denotes all continuous paths $\gamma :
[0,1] \rightarrow X$ with $\gamma(0)\in E$, $\gamma(1)\in F$, and
$\gamma(t)\in G$ for $t\in(0,1)$. Throughout, $(X,d,\mu)$ and
$(X^{\prime},d^{\prime},\mu^{\prime})$ are metric spaces with
locally finite Borel measures $\mu$ and $\mu^{\prime}$ such that $0
< \mu(B) < \infty$ for every ball $B$ in $X$.

\medskip
For $p \geqslant 1$, the {\it $p$-modulus} of $\Gamma$ is
$$M_{p}(\Gamma) = \inf_{\rho\in\operatorname{adm}\Gamma}
\int_{X} \rho^{p}(x)\,d\mu(x)$$ (with $M_{p}(\Gamma) = \infty$ if
$\operatorname{adm}\Gamma = \emptyset$). When every path in
$\Gamma_{1}$ has a restriction in $\Gamma_{2}$, we write $\Gamma_{1}
> \Gamma_{2}$ ($\Gamma_{1}$ is minorized by $\Gamma_{2}$), which
yields
$$\Gamma_{1} > \Gamma_{2} \implies M_{p}(\Gamma_{1}) \leqslant M_{p}(\Gamma_{2})$$
(\cite[Theorem 1]{Fu}). For $0 < r_{1} < r_{2} < \infty$, set
\begin{equation*}
A = A(x_0, r_{1}, r_{2}) = \{x\in X : r_{1} < d(x,x_0) < r_{2}\}.
\end{equation*}
Let $G$ and $G^{\prime}$ be domains of finite Hausdorff dimensions
$\alpha$ and $\alpha^{\prime} \geqslant 1$ in $(X,d,\mu)$ and
$(X^{\prime},d^{\prime},\mu^{\prime})$, and let $Q :G \rightarrow
[0,\infty]$ be measurable. For $x_0\in\partial G$ and $0 < r_{1} <
r_{2} < \infty$, put $S_{i} := S(x_0,r_{i})$, $i=1,2$. Given $p,q
\geqslant 1$, a mapping $f: G \rightarrow G^{\prime}$ is called a
ring $Q$-mapping at $x_0\in\partial G$ with respect to $(p,q)$ if
\begin{equation}\label{eq2*!A}
M_{p}(f(\Gamma(S_{1}, S_{2}, A))) \leqslant \int\limits_{A\cap G}
Q(x)\,\eta^{q}(d(x,x_0))\,d\mu(x)
\end{equation}
for every measurable $\eta : (r_{1}, r_{2}) \rightarrow [0,\infty]$
satisfying
\begin{equation}\label{eqA2}
\int_{r_{1}}^{r_{2}} \eta(r)\,dr \geqslant 1.
\end{equation}
The boundary of $G$ is strongly accessible with respect to
$p$-modulus at $x_0\in\partial G$ if for every neighborhood $U$ of
$x_0$ there exist a compact set $E\subset G$, a neighborhood
$V\subset U$ of $x_0$, and $\delta > 0$ such that
$$M_{p}(\Gamma(E, F, G))\geqslant \delta$$
for every continuum $F\subset G$ meeting $\partial U$ and $\partial
V$; $\partial G$ is strongly accessible if this holds at all
$x_0\in\partial G$.

\medskip
For metric spaces $X$ and $Y$, a mapping $f: X \rightarrow Y$ is
discrete if $f^{-1}(y)$ is discrete for all $y\in Y$, and open if
images of open sets are open. For a domain $D\subset X$ and
$b\in\partial D$, the cluster set $C(f,b)$ consists of all $z\in Y$
such that $f(b_k)\rightarrow z$ along some sequence
$\{b_{k}\}_{k=1}^{\infty}$ in $D$ with $b_k\rightarrow b$; for
non-empty $E\subset\partial D$, $C(f,E) = \bigcup\limits_{b\in E}
C(f,b)$.

\medskip
Given a domain $G$ in $(X,d,\mu)$, following \cite{IR} a function
$\varphi : G\rightarrow {\Bbb R}$ has finite mean oscillation at
$x_0\in\overline{G}$ ($\varphi \in \operatorname{FMO}(x_0)$) if
$\varphi$ is $\mu$-integrable on $B(x_0,\varepsilon)$ for some
$\varepsilon > 0$ and
\begin{equation}\label{eq13.4.111}
\varlimsup_{\varepsilon\rightarrow 0}
\frac{1}{\mu(B(x_0,\varepsilon))} \int\limits_{B(x_0,\varepsilon)}
|\varphi(x) - \overline{\varphi}_{\varepsilon}|\,d\mu(x) < \infty,
\end{equation}
where $\overline{\varphi}_{\varepsilon} =
\frac{1}{\mu(B(x_0,\varepsilon))} \int\limits_{B(x_0,\varepsilon)}
\varphi(x)\,d\mu(x)$ and $B(x_0,\varepsilon) = \{x\in G : d(x,x_0) <
\varepsilon\}$.

\medskip
Compare the next theorem with \cite{KS$_1$} and \cite{KS$_4$}.

\medskip
\begin{theorem}\label{th4}
{\sl\, Let $D$ and $D^{\prime}$ be domains of finite Hausdorff
dimensions $\alpha$ and $\alpha^{\prime} \geqslant 2$ in $(X,d,\mu)$
and $(X^{\prime},d^{\prime},\mu^{\prime})$, respectively, and let
$p,q \geqslant 1$, $q \leqslant \alpha^{\prime}$. Assume $X$ is
complete, locally connected, and locally compact, supports an
$\alpha$-Poincar\'e inequality, and $\mu$ is doubling. Let $Q : X
\rightarrow (0,\infty)$ be locally integrable, and let $f : D
\rightarrow D^{\prime}$, $D^{\prime} = f(D)$, be an open discrete
ring $Q$-mapping on $\partial D$ with respect to $(p,q)$. Let
$E\subset X^{\prime}$ be closed and $E_0\subset X$ be a set such
that $\overline{D}$ and $\overline{D^{\prime}}$ are compacta and:
\begin{enumerate}
\item $f^{\,-1}(E) \subset E_0$, $E_0$ is nowhere dense in $D$, and
$D$ is finitely connected on $E_0$ (for every $z_0\in E_0$ and
neighborhood $\widetilde{U}$ of $z_0$, there is a neighborhood
$\widetilde{V}\subset\widetilde{U}$ of $z_0$ such that
$(D\cap\widetilde{V})\setminus E_0$ has finitely many components);
\item there is $1 \leqslant m < \infty$, $m\in {\Bbb N}$, such that
for every $x_0\in\partial D$ and neighborhood $U$ of $x_0$, there is
a neighborhood $V\subset U$ such that $V\cap D$ has finitely many
components while $(V\cap D)\setminus E_0$ has at most $m$
components;
\item $C(f,\partial D) \subset E$ and each component of
$D^{\prime}\setminus E$ has boundary strongly accessible with
respect to $p$-modulus.
\end{enumerate}
If $Q \in \operatorname{FMO}(\partial D),$ then $f$ admits a
continuous extension $f:\overline{D}_{P} \rightarrow
\overline{D^{\prime}}$ with $f(\overline{D}_{P}) =
\overline{D^{\prime}}$.}
\end{theorem}

\medskip
For $[E_{k}]\in E_{D}$ with
$f([E_{k}])\in\partial D^{\prime}$, we set $f([E_{k}]) :=
\lim\limits_{k\rightarrow\infty} f(x_{k})$ for any sequence
$\{x_{k}\}_{k=1}^{\infty}$ with $x_{k}\rightarrow [E_{k}]$ as
$k\rightarrow\infty$; Theorem~\ref{th4} ensures that this limit
exists and does not depend on the choice of
$\{x_{k}\}_{k=1}^{\infty}$.

\section{Main Lemmas}

While known in Euclidean space for domains locally connected on the
boundary, the lemma below treats metric domains with more general
prime-end boundary geometry.

\medskip
\begin{lemma}\label{lem2}
{\it\, Let $D$ be a domain of finite Hausdorff dimension $\alpha$ in
$(X,d,\mu)$, with $X$ complete, locally connected, and locally
compact, supporting an $\alpha$-Poincar\'{e} inequality and a
doubling measure $\mu$.

\medskip
(i)\, Suppose $E$ is closed and nowhere dense in $D$, and $D$ is
finitely connected on $E$ (for each $z_0\in E$ and neighborhood
$\widetilde{U}$ of $z_0$, there exists a neighborhood
$\widetilde{V}\subset \widetilde{U}$ of $z_0$ such that $(D\cap
\widetilde{V})\setminus E$ has finitely many components).

\medskip
(ii)\, Suppose also that for some $1\leqslant m<\infty$, $m\in {\Bbb
N}$, every $x_0\in \partial D$ and neighborhood $U$ of $x_0$ admit a
neighborhood $V\subset U$ such that $V\cap D$ has finitely many
components and $(V\cap D)\setminus E$ has at most $m$ components.

If $x_k, y_k\in D\setminus E$, $k=1,2,\ldots$, converge to $P=[E_k]$
as $k\rightarrow\infty$, then $I(P)=x_0$ for some $x_0\in \partial
D$, and there exist subsequences $x_{k_l}$, $y_{k_l}$ and a chain
$[W_l]$ in $P$, $l=1,2,\ldots$, such that $x_{k_l}$ and $y_{k_l}$
can be joined by a path $\gamma_l$ in $W_l$ meeting $E$ in at most
$m-1$ points.}
\end{lemma}

\medskip
\begin{proof}
We adapt elements of the proof of \cite[Lemma~2.1]{DS}. First,
$I(P)=x_0$ for some $x_0\in \partial D$ by
\cite[Theorem~10.8]{ABBS}. By \cite[Remark~4.5]{ABBS} and
\cite[Remark~2.6]{ABBS}, we may assume each $E_l$ is open and path
connected.

\medskip
Set $U_k=B(x_0, 2^{\,-k})$, $k=1,2,\ldots$, and choose neighborhoods
$V_k\subset U_k$ by condition~(ii). By
\cite[Proposition~7.10]{ABBS}, $x_0$ is accessible through $[E_k]$
via a path $\gamma:[0, 1]\rightarrow X$ with $\gamma(1)=x_0$,
$\gamma([0, 1))\subset D$, and for each $k$ some $0<t_k<1$ with
$\gamma([t_k , 1))\subset E_k$. Pick $0<p_k<1$ so that $\gamma([p_k
, 1))\subset V_k$, and let $W_k$ be the component of $V_k\cap D$
containing $\gamma([p_k , 1))$. Since $D$ is connected and $E_1\ne
D$, we have $\partial E_1\cap D\ne\varnothing$
(\cite[Theorem~I.5.46]{Ku}). Since $d(D\cap \partial E_{k+1}, D\cap
\partial E_k)>0$ for all $k$, we may take $x_0\not\in
\overline{E_k}$. For $r_1:=d(x_0, \partial E_{1}\cap D)$ and
$2^{\,-k_1}<r_1$, we have $W_{k_1}\subset E_1$: indeed,
$\gamma(t)\in W_{k_1}\cap E_1$ for $t>\max\{t_1, p_{k_1}\}$, and if
$W_{k_1}\setminus E_1\ne\varnothing$, \cite[Theorem~I.5.46]{Ku}
would yield $x\in W_{k_1}\cap \partial E_1\cap D\subset B(x_0,
2^{\,-k_1})$, contradicting $2^{\,-k_1}<r_1$. Next, since $\partial
W_{k_1}\cap D\subset \partial V_{k_1}$ and $x_0\in {\rm
Int}\,V_{k_1}$, we have $l_1:=d(x_0, \partial W_{k_1}\cap D)>0$.
Choose $q_1\in {\Bbb N}$ with $E_{q_1}\subset B(x_0, l_1)\cap D$
(cf.\ \cite[relation~(2.2)]{Sev$_1$}). Because $\gamma(t)\in
W_{k_1}\cap E_{q_1}$ for $t>\max\{t_{q_1}, p_{k_1}\}$, if
$E_{q_1}\setminus W_{k_1}\ne\varnothing$ there would exist $x\in
E_{q_1}\cap \partial W_{k_1}\cap D\subset E_{q_1}\cap B(x_0, l_1)$,
impossible. Thus $E_{q_1}\subset W_{k_1}$. Repeating this gives
$E_{q_1}\subset W_{k_2}\subset E_{q_2}\subset W_{k_3}\ldots$.

\medskip
Hence $\{W_{k_l}\}$ is equivalent to $[E_k]$, so $[W_{k_l}]\subset
P$. Relabeling if necessary, assume $[W_l]\in P$ with $W_l$ a
component of $V_l\cap D$, $d(V_l)\rightarrow 0$ as
$l\rightarrow\infty$, and $(W_l\cap D)\setminus E$ having at most
$m$ components.

\medskip
Passing to subsequences and relabeling them as $x_l, y_l\in W_l$,
choose a path $\gamma_l:[0, 1]\rightarrow W_l$ from $x_l$ to $y_l$.
Let $K_1$ be the component of $W_l\setminus E$ containing $x_l$. If
$y_l\in K_1$, we are done. Otherwise, we claim that
\begin{equation}\label{eq4}
|\gamma_l|\cap (D\setminus \overline{K_1})\ne \varnothing\,.
\end{equation}
Indeed, $y_l$ lies in some component $K_*$ of $W_l\setminus E$ with
$K_*\ne K_1$. If $y_l\in \overline{K_1}$, a sequence $z_s\in K_1$
with $z_s\rightarrow y_l$ would force $y_l\in K_1$ because
components of $W_l\setminus E$ are closed in $W_l\setminus E$ and
disjoint (\cite[Theorem~1.5.III]{Ku}), a contradiction.

\medskip
By~(\ref{eq4}), define
\begin{equation}\label{eq5A}
t_1=\sup\limits_{t\geqslant 0: \gamma_l(t)\in \overline{K_1}}t\in
(0, 1), \qquad z_1=\gamma_l(t_1)\in W_l\,.
\end{equation}
Then $z_1\in E$: if $z_1\in K_{**}$ for a component $K_{**}$ of
$W_l\setminus E$, closedness in $W_l\setminus E$ gives $K_{**}=K_1$,
and openness of $K_1$ (\cite[Theorem~4.6.II]{Ku}) gives
$t^{\,*}_{1}>t_1$ with $\gamma_l([t_1, t^{\,*}_{1}])\subset K_1$,
contradicting~(\ref{eq5A}).

\medskip
There exists another component $K_2$ of $W_l\setminus E$ with
$z_1\in\partial K_2$; indeed, $\gamma_l(t)\not\in\overline{K_1}$ for
$t>t_1$, so we can pick $z^s_1\in W_l\setminus E$ with
$z^s_1\rightarrow z_1$ as $s\rightarrow\infty$ (as $E$ is nowhere
dense in $D$ and $W_l$ is open), and since there are at most $m$
components of $W_l\setminus E$, one of them, say $K_2$, contains
infinitely many $z^s_1$, giving $z_1\in\partial K_2$.

Each component $K$ of $W_l\setminus E$ is finitely connected at
every $z_0\in\partial K$ because $D$ is finitely connected on $E$.
By \cite[Theorem~10.8]{ABBS}, $z_1$ is accessible in $K_1$, so we
may replace $\gamma_l|_{[0, t_1]}$ by a path in $K_1$ on $[0, t_1)$
tending to $z_1$ as $t\rightarrow t_1-0$. Two cases arise:

\medskip
a) $y_l\in K_2$. Join $y_l$ and $z_1$ by a path $\alpha_1:(t_1,
1]\rightarrow K_2$ tending to $z_1$ as $t\rightarrow t_1+0$
(\cite[Theorem~10.8]{ABBS}). Concatenating $\gamma_l|_{[0, t_1]}$
and $\alpha_1$ gives a path in $W_l$ meeting $E$ only at $z_1$.

\medskip
b) $y_l\not\in K_2$. Set
\begin{equation}\label{eq7D}
t_2=\sup\limits_{t\geqslant t_1: \gamma_l(t)\in \overline{K_2}}t\,.
\end{equation}
As before: $(b_1)$ $z_2=\gamma_l(t_2)\in W_l\cap E$; $(b_2)$ there
is a component $K_3$ of $W_l\setminus E$, $K_1\ne K_3\ne K_2$, with
$z_2\in\partial K_3$; $(b_3)$ by \cite[Theorem~10.8]{ABBS} we may
assume $\gamma_l|_{(t_1, t_2)}\subset K_2$ tends to $z_1$ as
$t\rightarrow t_1+0$ and to $z_2$ as $t\rightarrow t_2-0$. If
$y_l\in K_3$, joining $y_l$ to $z_2$ by a path $\alpha_2:(t_2,
1]\rightarrow K_3$ tending to $z_2$ as $t\rightarrow t_2+0$ gives a
path in $W_l$ meeting $E$ only at $z_1$ and $z_2$. Otherwise, if
$y_l\not\in K_3$, set
\begin{equation}\label{eq7E}
t_3=\sup\limits_{t\geqslant t_2: \gamma_l(t)\in \overline{K_3}}t\,,
\end{equation}
and iterate. Since at each step the remaining path avoids the
closures of previous components and there are at most $m$ components
in $W_l\setminus E$, the process terminates at some $1\leqslant
\widetilde{p}\leqslant m$ with $y_l\in K_{\widetilde{p}}$ and points
$z_1,\ldots,z_{\widetilde{p}-1}\in E$. Joining $y_l$ to
$z_{\widetilde{p}-1}$ in $K_{\widetilde{p}}$ as $t\rightarrow
t_{\widetilde{p}-1}+0$ and concatenating with $\gamma_l|_{[0,
t_{\widetilde{p}-1}]}$ yields a path in $W_l$ from $x_l$ to $y_l$
containing at most $m-1$ points of $E$.~$\Box$
\end{proof}

\medskip
For metric spaces $X$ and $X^{\prime}$, a discrete open mapping $f:D
\rightarrow X^{\,\prime}$ on $D\subset X$, a path $\beta:
[a,\,b)\rightarrow X^{\,\prime}$, and
$x\in\,f^{\,-1}\left(\beta(a)\right)$, a path $\alpha:
[a,\,c)\rightarrow D$ is a {\it maximal $f$-lifting} of $\beta$
starting at $x$ if: (1) $\alpha(a)=x$; (2)
$f\circ\alpha=\beta|_{[a,\,c)}$; (3) no path $\alpha^{\prime}:
[a,\,c^{\prime})\rightarrow D$ with $c<c^{\prime}\leqslant b$
satisfies $\alpha=\alpha^{\prime}|_{[a,\,c)}$ and $f\circ
\alpha^{\,\prime}=\beta|_{[a,\,c^{\prime})}$. For
$X=X^{\,\prime}={\Bbb R}^n$, every such path has a maximal
$f$-lifting (\cite[Corollary~II.3.3]{Ri}), and for general spaces
\cite{SM} established:

\medskip
\begin{lemma}\label{lem9}
{\sl\, Let $X$ and $X^{\,\prime}$ be locally compact metric spaces,
$X$ locally connected, $D\subset X$ a domain, and $f:D \rightarrow
X^{\,\prime}$ discrete and open. For any path $\beta:
[a,\,b)\rightarrow X^{\,\prime}$ and $x\in\,f^{\,-1}(\beta(a))$,
there exists a maximal $f$-lifting of $\beta$ starting at $x$.}
\end{lemma}

\medskip
The next lemma generalizes \cite{DS} (cf.\ \cite{Cr}, \cite{KS$_1$})
to prime ends in metric spaces.

\medskip
\begin{lemma}\label{lem1}
{\sl\, Let $p, q\geqslant 1$, $p\leqslant q$. Under the hypotheses
of Theorem~\ref{th4}, replace $Q\in FMO(\partial D)$ by: for each
$x_0\in \overline{D}$ there is a Lebesgue measurable function
$\psi:(0, \infty)\rightarrow (0, \infty)$ such that
\begin{equation} \label{eq5B}
I(\varepsilon,
\varepsilon_0):=\int\limits_{\varepsilon}^{\varepsilon_0}\psi(t)\,dt
< \infty
\end{equation}
for every $\varepsilon\in (0,\varepsilon_0)$, $I(\varepsilon,
\varepsilon_0)\rightarrow\infty$ as $\varepsilon\rightarrow 0$, and
\begin{equation} \label{eq29}
\int\limits_{\varepsilon<d(x,
x_0)<\varepsilon_0}Q(x)\cdot\psi^{\,q}(d(x, x_0)) \
d\mu(x)\,=\,o(I^{\,q}(\varepsilon, \varepsilon_0))\,,\quad
\varepsilon\rightarrow 0\,.
\end{equation}
Then $f$ extends continuously to $f:\overline{D}_P\rightarrow
\overline{D^{\,\prime}}$ with
$f(\overline{D}_P)=\overline{D^{\,\prime}}$.}
\end{lemma}

\medskip
\begin{proof}
Suppose the claim fails. By compactness of
$\overline{D^{\,\prime}}$, there exist $P\in E_D$ and sequences
$x_k, y_k\in D$, $k=1,2,\ldots$, with $x_k, y_k\rightarrow P$ as
$k\rightarrow \infty$, while $f(x_k)\rightarrow y$ and
$f(y_k)\rightarrow y^{\,\prime}\ne y$. Thus for some $\delta>0$ and
all $k\in {\Bbb N}$,
\begin{equation}\label{eq1B}
d^{\,\prime}(f(x_k), f(y_k))\geqslant \delta>0\,.
\end{equation}
Here $I(P)=b$ for some $b\in \partial D$
(\cite[Theorem~10.8]{ABBS}). Since $E_0$ is nowhere dense in $D$ and
$d$ and $m_P$ are equivalent near points of $D$ because $X$ is
locally connected (\cite[Theorem~10.8, Remark~9.1]{ABBS}), we may
choose sequences in $D\setminus E_0$ converging to $x_k$ and $y_k$;
by continuity of $f$ at $x_k$ and $y_k$, for each $k$ we may pick
points in $D\setminus E_0$ within $2^{\,-k}$ of $f(x_k)$ and
$f(y_k)$ in $d^{\,\prime}$, so replacing $x_k, y_k$ if needed we
assume $x_k, y_k\in D\setminus E_0$.

\medskip
By Lemma~\ref{lem2}, passing to subsequences (still denoted $x_k,
y_k$), there exist connected open sets $W_l$ in $P$ with $W_l\subset
B(b, 2^{\,-l})$, $l=1,2,\ldots$, and paths $\gamma_k:[0,
1]\rightarrow D$ joining $x_k$ to $y_k$ and meeting $E_0$ in at most
$m-1$ points.

\medskip
Then $f(\gamma_k)$ contains at most $m-1$ points of $E$: otherwise
$m$ points $c_j=f(\gamma_k(t_j))$, $0\leqslant
t_1\leqslant\dots\leqslant t_m\leqslant 1$, in $E$ would give $m$
points $\gamma_k(t_j)\in f^{\,-1}(E)\subset E_0$ on $\gamma_k$, a
contradiction. Let
$$c_{1}=f(\gamma_k(t_1)),\ldots,
c_l=f(\gamma_k(t_l))\in E\,,\quad 0:=t_0\leqslant
t_1\leqslant\dots\leqslant t_l\leqslant 1:= t_{l+1}\,,\quad
1\leqslant l\leqslant m-1\,.$$
By~(\ref{eq1B}) and the triangle inequality,
\begin{equation}\label{eq6A}
\delta\leqslant d^{\,\prime}(f(x_k),
f(y_k))\leqslant\sum\limits_{r=0}^{l} d^{\,\prime}(f(\gamma_k(t_r)),
f(\gamma_k(t_{r+1}))\,,
\end{equation}
so for each $k$ there is $0\leqslant r=r(k)\leqslant m$ with
\begin{equation}\label{eq7}
d^{\,\prime}(f(\gamma_k(t_{r(k)})), f(\gamma_k(t_{r(k)+1}))\geqslant
\delta/(l+1)\geqslant \delta/m\,.
\end{equation}
Then $G_k:=|\gamma_k|_{(t_{r(k)}, t_{r(k)+1})}|$ lies in
$W_k\setminus E_0\subset W_1\setminus E_0$. Since $W_1\setminus E_0$
has at most $m$ components, one component $K_1$ contains $G_k$ for
infinitely many $k$ (assume all $k$).

\medskip
Since $K_1$ is connected and disjoint from $f^{\,-1}(E)\subset E_0$,
$f(K_1)$ is a connected subset of $D^{\,\prime}\setminus E$ and
hence lies in a single component $K$ of $D^{\,\prime}\setminus E$.
Passing to a subsequence, $w_k:=f(\gamma_k(t_{r(k)}))\rightarrow
w_0\in \overline{D^{\,\prime}}$; clearly $w_0\in E$ (either
infinitely many $w_k\in E$, or else $w_k=f(x_k)$ and $y\in E$).

Since $\partial K$ is strongly accessible with respect to
$p$-modulus, for any neighborhood $U$ of $w_0$ with
$d^{\,\prime}(U)<\delta/2m$ there exist a compactum
$C_0^{\,\prime}\subset K$, a neighborhood $V\subset U$ of $w_0$, and
$P_0>0$ such that
\begin{equation}\label{eq1}
M_p(\Gamma(C_0^{\,\prime}, F, K))\geqslant P_0>0
\end{equation}
for every continuum $F\subset K$ meeting $\partial U$ and $\partial
V$. By~(\ref{eq7}), for large $k$, $f(G_k)$ contains a continuum
$\widetilde{G}_k\subset K$ meeting $\partial U$ and $\partial V$, so
by~(\ref{eq1}),
\begin{equation}\label{eq1C}
M_p(\Gamma(\widetilde{G}_k, C^{\,\prime}_0, K))\geqslant P_0>0\,,
\qquad k=1,2,\ldots\,.
\end{equation}
Let $\Gamma_k$ be the family of half-open paths $\beta_k:[a,
b)\rightarrow K$ with $\beta_k(a)\in \widetilde{G}_k$ and
$\lim_{t\rightarrow b-0}\beta_k(t):=B_k\in C_0^{\,\prime}$.
By~(\ref{eq1C}),
\begin{equation}\label{eq4A}
M_p(\Gamma_k)=M_p(\Gamma(\widetilde{G}_k, C^{\,\prime}_0,
K))\geqslant P_0>0\,, \qquad k=1,2,\ldots\,.
\end{equation}
By Lemma~\ref{lem9}, let $\Gamma_k^{\,\prime}$ be the family of
maximal $f$-liftings $\alpha_k:[a, c)\rightarrow D$ of paths in
$\Gamma_k$ starting at $|\gamma_k|$.

We cannot have $\alpha_k(t_m)\rightarrow \partial D$ as
$t_m\rightarrow c$: if so, compactness of $\overline{D}$ and
$\partial D$ would give $w_m\in\partial D$ with $d(\alpha_k(t_m),
w_m)\rightarrow 0$ and $w_m\rightarrow w_0\in\partial D$, so
$d(\alpha_k(t_m), w_0)\rightarrow 0$ while
$f(\alpha_k(t_m))=\beta_k(t_m)\rightarrow \beta_k(c)$, forcing
$\beta_k(c)\in C(f, \partial D)\subset E$, which contradicts
$\beta_k\subset K\subset D^{\,\prime}\setminus E$.

\medskip
Thus $C(\alpha_k, c)\subset D$. As in \cite[Lemma~2.1]{Sev$_2$}, the
cluster set
$$G=\left\{x\in X:\, x=\lim\limits_{m\rightarrow\,\infty}
\alpha_k(t_m)
 \right\}\,,\quad t_m\,\in\,[a,\,c)\,,\quad
 \lim\limits_{m\rightarrow\infty}t_m=c\,,$$
is nonempty and connected by Cantor's intersection property on the
compactum $\overline{|\alpha_k|}$ and \cite[Theorem~5.II.5,
$\S\,47$]{Ku}. Since $f(\alpha_k(t_m))=\beta_k(t_m)\rightarrow
\beta_k(c)$ and $f$ is continuous and discrete, $G$ is a singleton,
so $\alpha_k$ extends continuously to $[a, c]$ with
$f(\alpha_k(c))=\beta_k(c)$. If $c\ne b$, Lemma~\ref{lem9} extends
$\alpha_k$ past $c$, contradicting maximality; hence $c=b$ and
$\alpha_k:[a, b]\rightarrow D$ is a complete lifting with
$\alpha_k(b)\in f^{\,-1}(C^{\,\prime}_0)$.

\medskip
Since $C^{\,\prime}_0\subset K\subset D^{\,\prime}\setminus E$ and
$C(f, \partial D)\subset E$, compactness of
$\overline{D^{\,\prime}}$ implies $r_0:=d(f^{\,-1}(C^{\,\prime}_0),
\partial D)>0$, so
\begin{equation}\label{eq13}
d(f^{\,-1}(C^{\,\prime}_0), \partial D)\geqslant r_0>0
\qquad\text{and}\qquad f^{\,-1}(C^{\,\prime}_0)\subset D\setminus
B(b, r_0)\,.
\end{equation}
For $2^{\,-k}<\varepsilon_0<r_0$, since $|\gamma_k|\subset
W_k\subset B(b, 2^{\,-k})$, we have
\begin{equation}\label{eq15}
\Gamma_k^{\,\prime}>\Gamma(S(b, 2^{\,-k}), S(b, \varepsilon_0),
D)\,,
\end{equation}
(\cite[Theorem~1.I.5, \S46]{Ku}). Setting
$$\eta(t)=\left\{
\begin{array}{rr}
\psi(t)/I(2^{\,-k}, \varepsilon_0), &   t\in (2^{\,-k},
\varepsilon_0),\\
0,  &  t\in {\Bbb R}\setminus (2^{\,-k}, \varepsilon_0)\,,
\end{array}
\right. $$
which satisfies~(\ref{eqA2}) on $(2^{\,-k}, \varepsilon_0)$,
condition~(\ref{eq2*!A}) and~(\ref{eq5B})--(\ref{eq29}) give
\begin{equation}\label{eq3}
M_p(\Gamma_k)= M_p(f(\Gamma_k^{\,\prime}))\leqslant
\Delta(k)\rightarrow 0\,,\qquad k\rightarrow \infty\,,
\end{equation}
contradicting~(\ref{eq4A}). Hence $f$ extends continuously to
$f:\overline{D}_P\rightarrow \overline{D^{\,\prime}}$, and
$f(\overline{D}_P)=\overline{D^{\,\prime}}$ follows as in the second
part of \cite[Lemma~2.1]{Sev$_1$}.~$\Box$
\end{proof}

\medskip
The next statement is \cite[Lemma~13.2]{MRSY}.

\medskip
\begin{proposition}\label{pr3_1}
{\sl Let $G$ be a domain in an upper $\alpha$-regular metric space
$(X, d, \mu)$, $\alpha\geqslant 2$, with $x_0\in \overline{G}$ and
$Q:G\rightarrow [0, \infty]$ in $FMO(x_0)$. If
$$\mu(G\cap B(x_0, 2r))\leqslant
\gamma\cdot\log^{\alpha-2}\frac{1}{r}\cdot \mu(G\cap B(x_0, r))$$
for some $r_0>0$ and all $r\in (0, r_0)$, then
$$
\int\limits_{\varepsilon<d(x, x_0)<\varepsilon_0}
Q(x)\cdot\psi^{\,\alpha}(d(x, x_0))\,
d\mu(x)=o(I^{\alpha}(\varepsilon, \varepsilon_0))\,,\qquad
\varepsilon\rightarrow 0\,,
$$
where $I(\varepsilon,
\varepsilon_0):=\int\limits_{\varepsilon}^{\varepsilon_0}\psi(t)\,dt$
and $\psi(t):=\frac{1}{t\log\frac{1}{t}}$.}
\end{proposition}

\medskip
{\it Proof of Theorem~\ref{th4}.} Taking
$\psi(t)=\log^{-\alpha/q}\frac{1}{t}$ in Proposition~\ref{pr3_1}
shows that $Q\in FMO(\partial D)$ implies~(\ref{eq5B})--(\ref{eq29})
at $\partial D$, so Lemma~\ref{lem1} applies.~$\Box$

\section{The equicontinuity of the families}

Following \cite{Na$_2$}, a domain $D\subset X$ is {\it uniform} with
respect to $p$-modulus ($p\geqslant 1$) if for each $r>0$ there is
$\delta>0$ such that $M_{p}(\Gamma(F, F^{\,*}, D))\geqslant\delta$
whenever $F, F^{\,*}\subset D$ are continua of diameter at least
$r$. Domains $\{D_i\}_{i\in I}$ are {\it equi-uniform} with respect
to $p$-modulus if the same $\delta$ works for each $D_i$.

\medskip
For domains $D$ and $D^{\,\prime}$ of finite Hausdorff dimensions
$\alpha$ and $\alpha^{\prime}\geqslant 2$ in $(X,d,\mu)$ and
$(X^{\,\prime},d^{\,\prime}, \mu^{\,\prime})$, $p, q\geqslant 1$,
$q\leqslant \alpha^{\prime}$, closed sets $E\subset D$, $E_*\subset
D^{\,\prime}$, and measurable $Q:D\rightarrow [0, \infty]$, let
$\frak{F}(D)$ denote all open discrete mappings $f:D\rightarrow
D^{\,\prime}$ satisfying~(\ref{eq2*!A})--(\ref{eqA2}) at every
$x_0\in \partial D$ such that:

\medskip
1) $C(f, \partial D)\subset E_*$,

\medskip
2) for each component $K$ of $D^{\,\prime}_f\setminus E_*$
($D^{\,\prime}_f:=f(D)$), there is a continuum $K_f\subset K$ with
$d^{\,\prime}(K_f)\geqslant \delta$ and $d(f^{\,-1}(K_f), \partial
D)\geqslant \delta>0$,

\medskip
3) $f^{\,-1}(E_*)\subset E$.

\medskip
\begin{theorem}\label{th4_1} {\sl\, Let $D$ and $D^{\,\prime}$
be domains of finite Hausdorff dimensions $\alpha$ and
$\alpha^{\,\prime}\geqslant 2$ in $(X,d,\mu)$ and
$(X^{\,\prime},d^{\,\prime}, \mu^{\,\prime})$, respectively, with
$p, q\geqslant 1$, $q\leqslant \alpha^{\,\prime}$, $X$ complete,
locally connected, and locally compact supporting an
$\alpha$-Poincar\'{e} inequality, and $\mu$ doubling. Suppose
$\overline{D}$ and $\overline{D^{\,\prime}}$ are compacta and:

\medskip
1) $E$ is nowhere dense in $D$ and $D$ is finitely connected on $E$;

\medskip
2) there is $1\leqslant m<\infty$, $m\in {\Bbb N}$, such that for
any $x_0\in \partial D$ and neighborhood $U$ of $x_0$ there is a
neighborhood $V\subset U$ such that $V\cap D$ has finitely many
components and $(V\cap D)\setminus E$ has at most $m$ components;

\medskip
3) the components of $D^{\,\prime}_f\setminus E_*$ are equi-uniform
over $f\in\frak{F}(D)$ with respect to $p$-modulus;

\medskip
4) $Q\in FMO(\partial D)$.

\medskip
Then every $f\in\frak{F}(D)$ extends continuously to $\partial D$,
and the family $\frak{F}(\overline{D})$ of extended mappings is
equicontinuous in $E_D:=\overline{D}_P\setminus D$: for any $P_0\in
E_D$ and $\varepsilon>0$ there is $\delta=\delta(\varepsilon,
P_0)>0$ such that $m_P(x, P_0)<\delta$ implies $d^{\,\prime}(f(x),
f(P_0))<\varepsilon$ for all $f\in\frak{F}(\overline{D})$, where
$m_P$ is the metric from Proposition~\ref{pr2}.}
\end{theorem}

\medskip
Theorem~\ref{th4_1} follows from Proposition~\ref{pr3_1} and the
next lemma.

\medskip
\begin{lemma}\label{lem3} {\it\, Under the hypotheses of
Theorem~\ref{th4_1}, replace $Q\in FMO(\partial D)$ by the condition
that for each $x_0\in \overline{D}$ there exists a Lebesgue
measurable function $\psi:(0, \infty)\rightarrow (0, \infty)$
satisfying~(\ref{eq5B}) for all $\varepsilon\in (0,\varepsilon_0)$,
$I(\varepsilon, \varepsilon_0)\rightarrow\infty$ as
$\varepsilon\rightarrow 0$, and~(\ref{eq29}). Then the conclusion of
Theorem~\ref{th4_1} holds.}
\end{lemma}

\medskip
\begin{proof} We first establish that for any $P_0\in E_D$ and
$\varepsilon>0$ there exists $\delta=\delta(\varepsilon, P_0)>0$
such that
\begin{equation}\label{eq1_A}
d^{\,\prime}(f(x), f(y))<\varepsilon
\end{equation}
whenever $m_P(x, P_0)<\delta$, $m_P(y, P_0)<\delta$, and $f\in
\frak{F}(D)$. Suppose not; then for some $P_0\in E_D$,
$\varepsilon_0>0$, and $\delta>0$, for each $k\in {\Bbb N}$ there
exist $x_k, y_k\in D$ with $m_P(x_k, P_0)<1/k$, $m_P(y_k, P_0)<1/k$,
and $f_k\in \frak{F}(D)$ such that, passing to a subsequence,
$f_k(x_k)\rightarrow y$, $f_k(y_k)\rightarrow y^{\,\prime}\ne y$,
and
\begin{equation}\label{eq1B_1}
d^{\,\prime}(f_k(x_k), f_k(y_k))\geqslant \delta>0\,.
\end{equation}
Here $I(P_0)=b$ for some $b\in \partial D$
(\cite[Theorem~10.8]{ABBS}). Since $E$ is nowhere dense in $D$ and
$d$ and $m_P$ are equivalent near points of $D$ (\cite[Theorem~10.8,
Remark~9.1]{ABBS}), we may replace $x_k, y_k$ by points in
$D\setminus E$ preserving the asymptotics of $f_k(x_k)$ and
$f_k(y_k)$.

\medskip
By Lemma~\ref{lem2}, along a subsequence (still denoted $x_k, y_k$),
there exist connected open sets $W_l$ in $P$ with $W_l\subset B(b,
2^{\,-l})$, $l=1,2,\ldots$, and paths $\gamma_k:[0, 1]\rightarrow D$
from $x_k$ to $y_k$ meeting $E$ in at most $m-1$ points.
Consequently, $f_k(\gamma_k)$ meets $E_*$ in at most $m-1$ points
(otherwise $m$ points of $E_*$ on $f_k(\gamma_k)$ would give $m$
points of $f_k^{\,-1}(E_*)\subset E$ on $\gamma_k$). Writing those
points of $E_*$ on $f_k(\gamma_k)$ as $c_r=f_k(\gamma_k(t_r))$,
$r=1,\ldots,l$, with $0:=t_0\leqslant t_1\leqslant\dots\leqslant
t_l\leqslant 1:=t_{l+1}$, $1\leqslant l\leqslant
m-1$,~(\ref{eq1B_1}) and the triangle inequality give
\begin{equation}\label{eq6A_1}
\delta\leqslant d^{\,\prime}(f_k(x_k),
f_k(y_k))\leqslant\sum\limits_{r=0}^{l}
d^{\,\prime}(f_k(\gamma_k(t_r)), f_k(\gamma_k(t_{r+1}))\,,
\end{equation}
so for each $k$ there is $0\leqslant r=r(k)\leqslant m$ with
\begin{equation}\label{eq7_1}
d^{\,\prime}(f_k(\gamma_k(t_{r(k)})),
f_k(\gamma_k(t_{r(k)+1}))\geqslant \delta/(l+1)\geqslant \delta/m\,.
\end{equation}
Passing to a subsequence, $G_k:=|\gamma_k|_{(t_{r(k)},
t_{r(k)+1})}|$ lies in a fixed component $K_1$ of $W_1\setminus E$.
Since $K_1$ is connected and $f_k(K_1)\cap E_*=\varnothing$,
$f_k(K_1)$ lies in a single component $K_k$ of
$D^{\,\prime}\setminus E_*$.

\medskip
By definition of $\frak{F}(D)$, there is a continuum $K_{f_k}\subset
K_k$ such that $d^{\,\prime}(K_{f_k})\geqslant \delta$ and
$d(f_k^{\,-1}(K_{f_k}), \partial D)\geqslant \delta>0$.
By~(\ref{eq7_1}), for large $k$, $f_k(G_k)$ contains a continuum
$\widetilde{G}_k\subset K_k$ with
$d^{\,\prime}(\widetilde{G}_k)\geqslant \delta/(2m)$.
Equi-uniformity of the components of $D^{\,\prime}_f\setminus E_*$
over $f\in\frak{F}(D)$ gives $P_0>0$ (independent of $k$) such that
\begin{equation}\label{eq1_1}
M_p(\Gamma(\widetilde{G}_k, K_{f_k}, K_k))\geqslant P_0>0\,,\quad
k=1,2,\ldots \,.
\end{equation}
For the family $\Gamma_k$ of half-open paths $\beta_k:[a,
b)\rightarrow K_k$ with $\beta_k(a)\in \widetilde{G}_k$ and
$\lim_{t\rightarrow b-0}\beta_k(t):=B_k\in K_{f_k}$,~(\ref{eq1_1})
gives
\begin{equation}\label{eq4A_1}
M_p(\Gamma_k)=M_p(\Gamma(\widetilde{G}_k, K_{f_k}, K_k))\geqslant
P_0>0\,, \qquad k=1,2,\ldots\,.
\end{equation}
Let $\Gamma_k^{\,\prime}$ be the family of maximal $f_k$-liftings
$\alpha_k:[a, c)\rightarrow D$ of paths in $\Gamma_k$ starting at
$|\gamma_k|$ (Lemma~\ref{lem9}).

\medskip
Repeating the boundary-cluster argument from Lemma~\ref{lem1} with
$E_*$ in place of $E$ and $f_k$ in place of $f$ shows that
$C(\alpha_k, c)\subset D$, so $\alpha_k$ extends to $[a, c]$ with
$f_k(\alpha_k(c))=\beta_k(c)$, and by maximality $c=b$, giving a
complete lifting $\alpha_k:[a, b]\rightarrow D$ with $\alpha_k(b)\in
f_k^{\,-1}(K_{f_k})$. Since $d(f_k^{\,-1}(K_{f_k}), \partial
D)\geqslant \delta>0$, we have $f_k^{\,-1}(K_{f_k})\subset
D\setminus B(b, \delta)$. For $2^{\,-k}<\varepsilon_0<\delta$ and
$|\gamma_k|\subset W_k\subset B(b, 2^{\,-k})$,
\begin{equation}\label{eq15_1}
\Gamma_k^{\,\prime}>\Gamma(S(b, 2^{\,-k}), S(b, \varepsilon_0),
D)\,,
\end{equation}
and using $\eta(t)$ as in Lemma~\ref{lem1} together
with~(\ref{eq2*!A})--(\ref{eqA2}) and~(\ref{eq5B})--(\ref{eq29})
yields
\begin{equation}\label{eq3_1}
M_p(\Gamma_k)= M_p(f_k(\Gamma_k^{\,\prime}))\leqslant
\Delta(k)\rightarrow 0\,,\qquad k\rightarrow \infty\,,
\end{equation}
contradicting~(\ref{eq4A_1}). This proves~(\ref{eq1_A}).

\medskip
Hence each $f\in \frak{F}(D)$ satisfies the Cauchy condition in
terms of $m_P$ at $P_0.$ Thus, $f(P_0):=\lim\limits_{y\rightarrow
P_0}f(y)$ exists in $D^{\,\prime}$, and passing to the limit as
$y\rightarrow P_0$ in~(\ref{eq1_A}) gives equicontinuity of
$\frak{F}(\overline{D})$ at $P_0$.~$\Box$

\end{proof}

\medskip
{\it Proof of Theorem~\ref{th4_1}} directly follows from
Lemma~\ref{lem3} and Proposition~\ref{pr3_1}.~$\Box$

\medskip
{\bf \noindent Victoria Desyatka} \\
Zhytomyr Ivan Franko State University,  \\
40 Velyka Berdychivs'ka Str., 10 008  Zhytomyr, UKRAINE \\
victoriazehrer@gmail.com

\medskip
{\bf \noindent Zarina Kovba} \\
Zhytomyr Ivan Franko State University,  \\
40 Velyka Berdychivs'ka Str., 10 008  Zhytomyr, UKRAINE \\
mazhydova@gmail.com

\medskip
\medskip
{\bf \noindent Evgeny Sevost'yanov} \\
{\bf 1.} Zhytomyr Ivan Franko State University,  \\
40 Velyka Berdychivs'ka Str., 10 008  Zhytomyr, UKRAINE \\
{\bf 2.} Institute of Applied Mathematics and Mechanics\\
of NAS of Ukraine, \\
19 Henerala Batyuka Str., 84 116 Slov'yans'k,  UKRAINE\\
esevostyanov2009@gmail.com

\end{document}